\documentclass[reqno]{amsart}

\usepackage{amsmath,amssymb,amsthm}

\usepackage{tikz}

\usepackage{caption}
\usepackage{graphicx}
\usepackage{graphics}
\usepackage{algorithm}
\usepackage{algorithmicx}
\usepackage{algpseudocode}
\usepackage{booktabs}
\usepackage{dsfont}

\newtheorem{theorem}{Theorem}

\begin{document}

\title[]{Fast Approximation of \\Sliced Wasserstein Distances}

\author[]{Fran\c{c}ois Cl\'ement}
\address{Department of Mathematics, University of Washington, Seattle}
 \email{fclement@uw.edu }

 \author[]{Stefan Steinerberger}
\address{Department of Mathematics and Department of Applied Mathematics, University of Washington, Seattle}
 \email{steinerb@uw.edu}

\begin{abstract} We discuss the problem of estimating the sliced Wasserstein distance between two sets of $n$ points in $\mathbb{R}^d$. The problem boils down to (quickly) selecting a limited number of $k$ lines going through the origin in $\mathbb{R}^d$ that are well-separated. There are sophisticated constructions when $d=3$ which are not known in higher dimensions: there, the current state of the art method is \textsc{UnifOrtho} (Rowland et al. 2019) which samples over randomly rotated orthonormal bases. The purpose of this note is to provide an explanation of the success of \textsc{UnifOrtho}, to identify symmetric spherical designs as a large family of estimators of this type and to provide a unified theory. We also propose a projective version of the Riesz energy which outperforms the usual Riesz energy, make recommendations for the user and illustrate the results.
\end{abstract}

\maketitle

\section{Introduction}
\subsection{Introduction} Suppose $X = \left\{x_1, \dots, x_n\right\} \subset \mathbb{R}^d$ and $Y = \left\{y_1, \dots, y_n \right\} \subset \mathbb{R}^d$ are two sets of $n$ points in $\mathbb{R}^d$. A problem commonly encountered in modern computer science and machine learning is quantifying how `different' the two sets are. This leads to well-known approaches involving optimal transport~\cite{villani}. An object of central interest is the Wasserstein distance $$W_p^p(X,Y) = \min_{ \pi \in S_n} \sum_{i=1}^{n} \|x_i - y_{\pi(i)}\|^p,$$
where the $\min$ ranges over all permutations $\pi:\left\{1,2,\dots,n\right\} \rightarrow \left\{1,2,\dots, n\right\}$.
The Wasserstein distance for $p=1$ is also known as the `earth mover distance' as it measures the minimal cost of physically transporting points in $X$ to look like the points in $Y$.
While extremely important in practical applications (image comparison~\cite{feydy}, generative modeling~\cite{salimans} or clustering~\cite{ho}), its applicability is limited by the high computational cost of $\mathcal{O}(n^3 \log{n})$ when $d \geq 2$~\cite{pe}. This is too costly, even for moderate $n$. 
The sliced Wasserstein distance was introduced in~\cite{bo,ra} as a Wasserstein-type quantity meant to circumvent this issue. The main insight is to realize that computing the Wasserstein distance is easy in $d=1$ dimension: it can be done by sorting the points, at cost $\mathcal{O}(n \log{n})$, and then matching the smallest points, the second-smallest points and so on. The sliced Wasserstein distance is defined by projecting $X$ and $Y$ onto all possible lines in $\mathbb{R}^d$ which go through the origin and evaluating the one-dimensional Wasserstein distance $W_p(\pi_\ell(X),\pi_{\ell}(Y))$ between the two projections for each direction $\ell$, i.e.,
$$ \mbox{SW}_p^p(X,Y) = \frac{1}{|\mathbb{S}^{d-1}|} \int_{\mathbb{S}^{d-1}} W^p_p(\pi_\ell(X),\pi_{\ell}(Y)) d\ell.$$
 This measure has been successfully used for domain adaptation~\cite{lee}, gradient flows~\cite{bonet} or Bayesian optimization~\cite{yi}. There is generally no closed form expression for the sliced Wasserstein distance, the integral has to be numerically approximated \cite{nad}. The idea is to take a set of finitely many lines, evaluate the sliced Wasserstein distances for these, and hope that the average will be close to the integral average.

\subsection{The problem}
We may think of the sliced Wasserstein distance $SW_p^p$ as the average of a function $f: \mathbb{S}^{d-1} \rightarrow \mathbb{R}_{\geq 0}$ over $\mathbb{S}^{d-1}$, where $f(\theta)$ is the Wasserstein cost when projecting onto the line that goes from 0 to $\theta$, i.e.
$$SW^p_p:=\frac{1}{|\mathbb{S}^{d-1}|} \int_{\mathbb{S}^{d-1}} f(\theta) d\theta.$$
Since this integral can typically not be computed in closed form, one uses quadratures: find a set $\left\{ \theta_1, \dots, \theta_k \right\} \subset \mathbb{S}^{d-1}$ such that 
$$ \frac{1}{k} \sum_{i=1}^{k} f(\theta_i) \sim \frac{1}{|\mathbb{S}^{d-1}|} \int_{\mathbb{S}^{d-1}} f(\theta) d\theta.$$
The question is now how to best choose the set $\left\{ \theta_1, \dots, \theta_k \right\}$. We note that each of the sliced computations has a cost of $\mathcal{O}(n \log{n})$ and thus $k \ll n^2$ is the only relevant regime. Since the overall computational cost scales as $\mathcal{O}(k n \log{n})$, one wants $k$ as small as possible. There have been three recent extensive numerical studies, by Nguyen-Bariletto-Ho~\cite{nguyen}, Petrovic-Bardenet-Desolneux \cite{pet} and Sisouk-Delon-Tierny~\cite{sisouk}, their main insights can be summarized as follows.

\begin{enumerate}
    \item In low dimensions, say $d \leq 5$, sophisticated constructions using low discrepancy sets tend to lead to good results. Some of these (for example the Fibonacci set on $\mathbb{S}^2 \subset \mathbb{R}^3$) only exist in specific dimensions. Others are less effective as the dimension increases. Expensive approaches (spherical sliced-Wasserstein~\cite{bonet_sliced} or Riesz energies) are good alternatives. 
    \item In intermediate to high dimensions, roughly $5 \leq d \leq 20$, using sets of lines $\left\{\theta_1, \dots, \theta_k\right\} \subset \mathbb{S}^{d-1}$ based on minimizing some type of Riesz energy
    $$ \sum_{i \neq j} \frac{1}{\| \theta_i - \theta_j\|^s} \rightarrow \min$$
    tend to be reasonable. However, this set requires a pre-computation time to find an approximate minimizer of the Riesz energy; finding such approximate minimizers tends to be relatively easy to do, it is a benign functional.
    \item In high-dimensions, say $d \geq 20$, all of these methods tend to be comparable to \textsc{UnifOrtho} proposed by Rowland, Hron, Tang, Choromanski, Sarlos and Weller \cite{rowland}. They take $\left\{\theta_1, \dots, \theta_d \right\} \subset \mathbb{S}^{d-1}$ to be a random rotation of the standard orthonormal basis $\left\{e_1, \dots, e_d\right\} \subset \mathbb{R}^d$ and then take $\left\{\theta_1, \dots, \theta_k\right\}$ to be a union of $\left\lceil k/d \right\rceil$ independent such sets. This randomized construction can be computed very quickly.
\end{enumerate}

Other approaches include \textit{determinantal point processes} which tend to lead to modest improvements.  Petrovic-Bardenet-Desolneux \cite{pet} conclude that their ``\textit{final recommendation for the computation of the sliced Wasserstein distance is to use randomized quasi-Monte Carlo in low dimensions and \textsc{UnifOrtho} in large dimensions}''. Moreover, the efficiency of \textsc{UnifOrtho} is, at the time of writing this manuscript, somewhat unclear: it shows a ``\textit{better rate of convergence in
practice. This might be due to the fact that the diversity of the samples is increased by the orthonormality constraint}'' (Sisouk-Delon-Tierny \cite{sisouk}). Indeed, as noted by
Petrovic-Bardenet-Desolneux \cite{pet}, ``\textit{One could expect some variance reduction coming from this very uniform spread, but there appears to be no such theoretical guarantee}''. 
We were motivated by trying to understand this situation. Our main results
\begin{enumerate}
    \item explain why \textsc{UnifOrtho} is indeed an excellent estimator
    \item but also show that, depending on the setting, it may not be \textit{the} best,
    \item by exhibiting an infinite family of which pure \textsc{UnifOrtho} is the (second) simplest example in the family but not in any way special
    \item while simultaneously also providing a refinement to Riesz-type methods that tend to be computationally competitive in all dimensions
    \item and we conclude with a number of recommendations.
\end{enumerate}

\begin{center}
    \begin{figure}[h!]
\begin{tikzpicture}
\node at (0,0) {\includegraphics[width=0.4\textwidth]{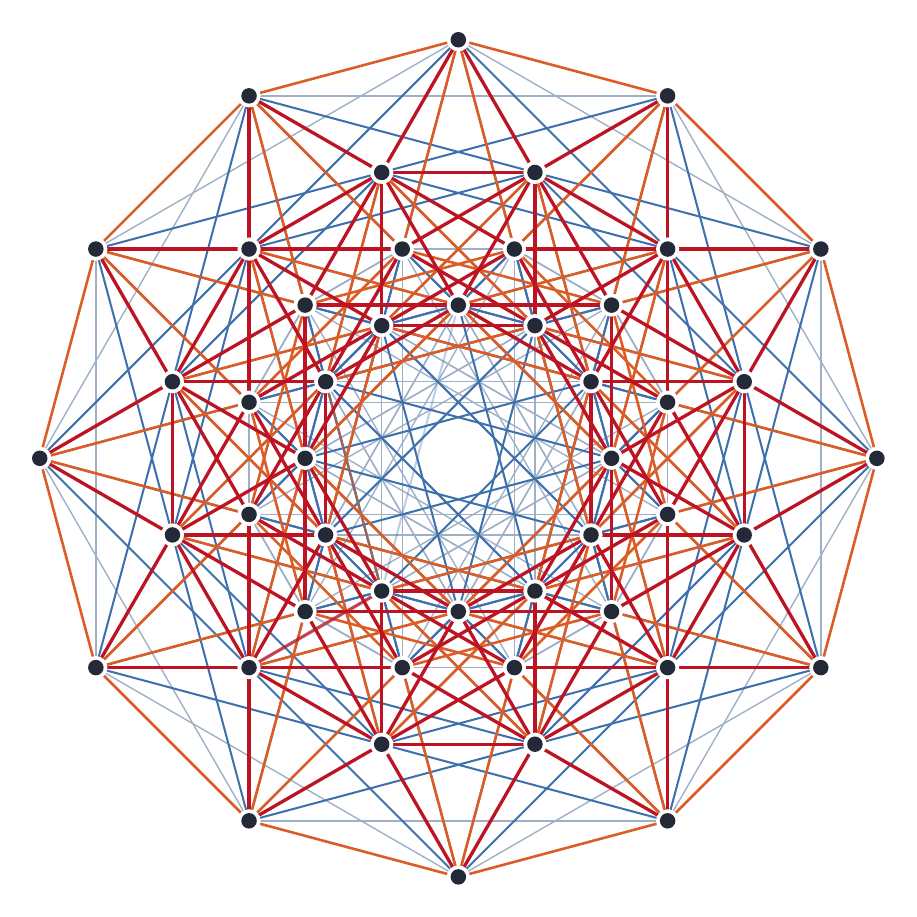}};
\node at (6,0) {\includegraphics[width=0.4\textwidth]{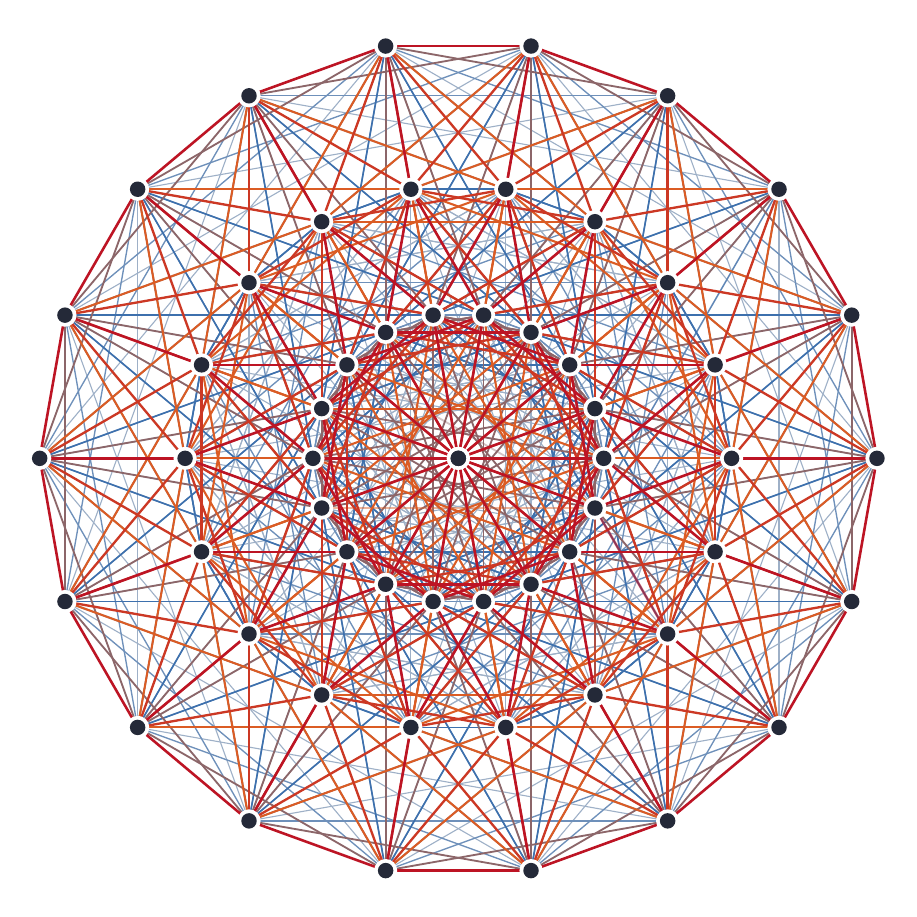}};
\end{tikzpicture}
\caption{Petrie projections of a very special set of 36 lines in $\mathbb{R}^6$ (left)
and a set of 28 lines in $\mathbb{R}^7$ (right)
with exceptional symmetry. They correspond to symmetric, spherical 5-designs (see \S 2.2).}
    \end{figure}
\end{center}

\section{Main Results}
 \S 2.1 contains a simple observation, the numerical confirmation is given in \S4.3.  Based on the idea suggested in \S 2.1, we suggest a reformulation of \textsc{UnifOrtho} as being part of a larger family in \S 2.2. The efficiency of this reformulation will be proven in \S 2.3 by providing a method outperforming \textsc{UnifOrtho} in $\mathbb{R}^3$ (including a rigorous variance estimator) and in \S 2.4 by discussing an example in $\mathbb{R}^7$. \S 2.5 provides the bigger picture and what to expect, we collect a number of very concrete recommendations for practitioners in \S 2.6.

\subsection{A projective perspective.} Our first observation was the following: in this particular type of discretization, we use $\theta \in \mathbb{S}^{d-1}$ to denote the line from $0$ to $\theta$. This, however,
means that $\theta$ and $-\theta$ denote the same line, a symmetry that is
not covered by any formulation using Riesz energies in the sense of
    $$ \sum_{i,j = 1 \atop i \neq j}^k \frac{1}{\| \theta_i - \theta_j\|^s} \rightarrow \min.$$
This is not a big problem in practice (and, indeed, Riesz-type configurations perform exceptionally well) but it can lead to some redundancy: for example, the minimal Riesz energy for $k=5$ points on $\mathbb{S}^2$ contains two antipodal points \cite{schwarz} which would correspond to using the same line twice. A natural remedy is to replace
 $$ \sum_{i,j = 1 \atop i \neq j}^k \frac{1}{\| \theta_i - \theta_j\|^s} \rightarrow \min \qquad \mbox{by} \qquad   \sum_{i,j = 1 \atop i \neq j}^k \frac{1}{\left(1 - \left\langle \theta_i, \theta_j \right\rangle^2\right)^{s/2}} \rightarrow \min,$$
which is a natural analogue in this setting \cite{chen, stein}.  Some basic numerical experiments, see \S 4, confirm this intuition, however, the precise behavior of minimizing configurations of either of these energies remains an open problem.

\subsection{Spherical Designs.} The considerations of \S 2.1 lead to a new perspective on \textsc{UnifOrtho}. Instead of taking a random rotation of the $d$ vectors of the unit basis $e_1, \dots, e_d$, we could also take a random rotation of the $2d$ vectors of the unit basis and its reflections $\pm e_1, \dots, \pm e_d$. This would be computationally wasteful since it doubles the computational cost without further increasing accuracy. However, the set of vectors
$\left\{\pm e_1, \dots, \pm e_d \right\} \subset \mathbb{R}^d$ has the property that it is a \textbf{spherical 3-design}. This means that, for any polynomial $p:\mathbb{R}^d \rightarrow \mathbb{R}$ with $\mbox{deg}(p) \leq 3$
$$ \frac{1}{|\mathbb{S}^{d-1}|} \int_{\mathbb{S}^{d-1}} p(\theta) d\theta = \frac{1}{2d} \sum_{1 \leq i \leq d \atop \varepsilon \in \left\{-1,1\right\}} p( \varepsilon e_i).$$
It is now a natural question whether \textsc{UnifOrtho} draws its strength 
from being a symmetric spherical 3-design with then the obvious symmetry factored out: antipodes $x, -x$ in the design get replaced by a single line. We can actually go a little bit further and even interpret classical \textsc{Monte Carlo} sampling in the same way: given an arbitrary vector $\|v\|=1$, we may consider the antipodal pair $\left\{-v, v\right\} \subset \mathbb{R}^d$ and realize that this (1) can be understood as a rotation of $\left\{- e_1, e_1 \right\}$ and (2) is also \textbf{a spherical 1-design}: this is a complicated way of saying that a linear polynomial $p:\mathbb{R}^d \rightarrow \mathbb{R}$ satisfies $p(v) + p(-v) = 2 \cdot p(0)$.

\begin{center}
    \begin{figure}[h!]
\begin{tikzpicture}
\draw [ultra thick, ->] (0,0) -- (10,0);
\draw [ultra thick] (0,-0.1) -- (0,0.1);
\node at (4, 1.3) {random rotation of};
\node at (0, 0.4) {$\left\{- e_1, e_1 \right\}$};
\node at (0, -0.4) {spherical 1-design};
\node at (0, -0.8) {\textsc{Monte Carlo}};
\draw [ultra thick] (4,-0.1) -- (4,0.1);
\node at (4, 0.4) {$\left\{\pm e_1, \dots, \pm e_d\right\}$};
\node at (4, -0.4) {spherical 3-design};
\node at (4, -0.8) {\textsc{UnifOrtho}};
\node at (8, -0.8) {\textsc{new methods}};
\draw [thick] (8,0) ellipse (1.5cm and 0.25 cm);
\end{tikzpicture}
\caption{Illustration of the main idea.}
    \end{figure}
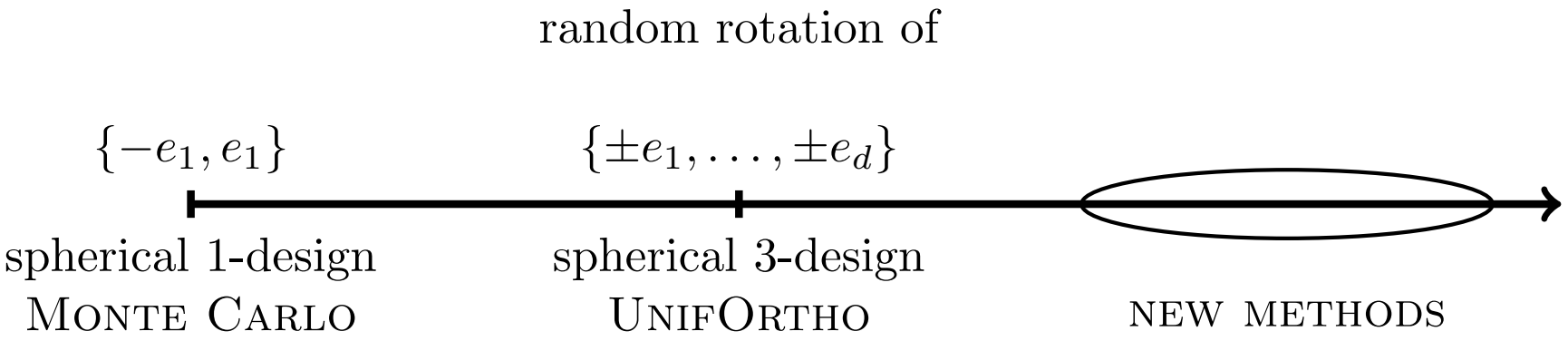
\end{center}

We argue that \textsc{Monte Carlo} and \textsc{UnifOrtho} should be interpreted as both corresponding to random rotations of a symmetric 1-design and a symmetric 3-design, respectively. Maybe a symmetric 5-design is even better? We will show that the answer is, in general, affirmative. Spherical designs have been intensively studied since the 1960s and there is an abundance of knowledge to draw from, we refer to the surveys of An-Zhuang \cite{an} and Bannai \& Bannai \cite{bannai}. We provide a general argument (in \S 3.1) but, for the sake of concreteness, limit our discussion very concretely to dimensions $\mathbb{R}^3$ (\S 2.3) and $\mathbb{R}^7$ (\S 2.4).

\subsection{A sample result for $\mathbb{R}^3$.} We now illustrate the main idea in $\mathbb{R}^3$. \textsc{UnifOrtho} is not a state-of-the-art method in $\mathbb{R}^3$ (Nguyen-Bariletto-Ho \cite{nguyen}), however, the three-dimensional space is well-suited to illustrate the main idea.  

\vspace{-5pt}
\begin{center}
    \begin{figure}[h!]
\begin{tikzpicture}
\node at (0,0) {\includegraphics[width=0.3\textwidth]{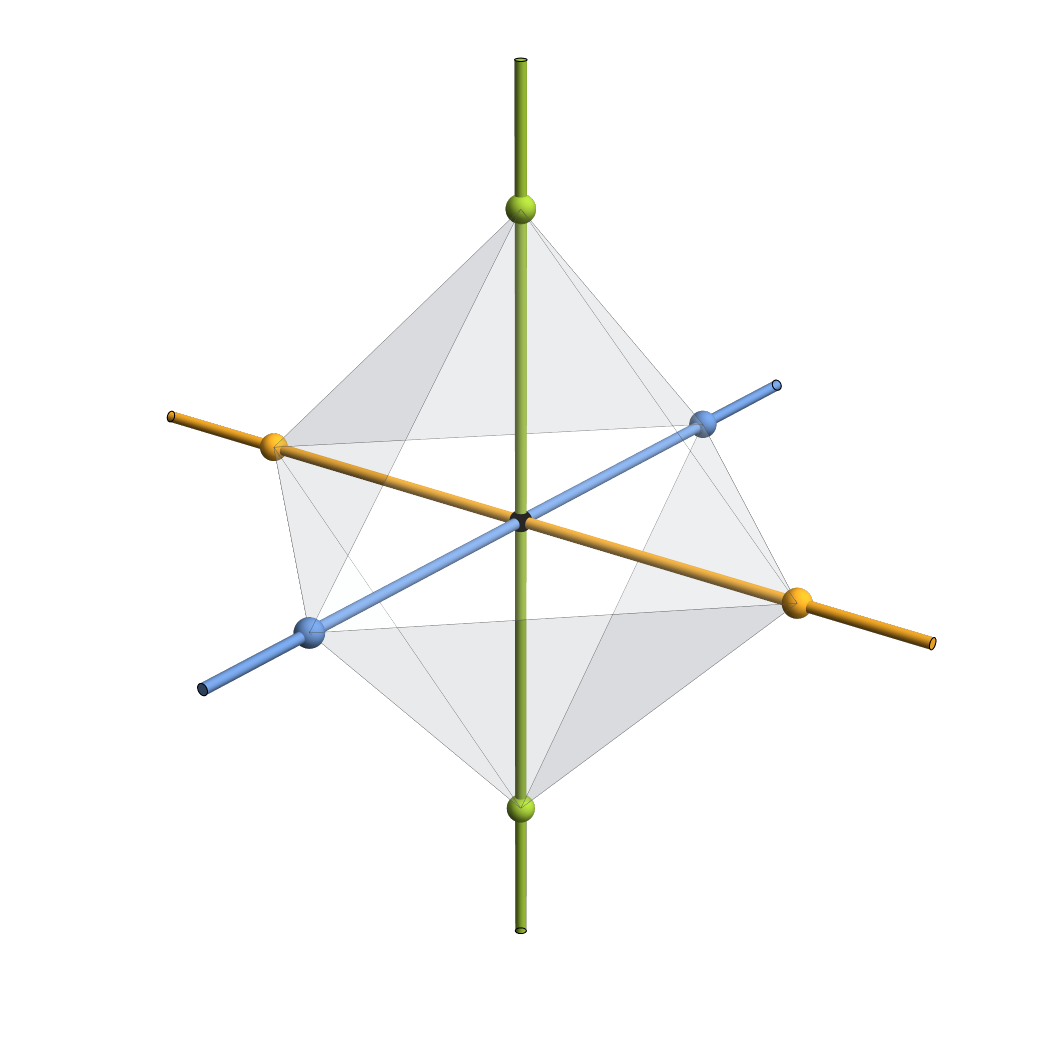}};
\node at (6,0) {\includegraphics[width=0.3\textwidth]{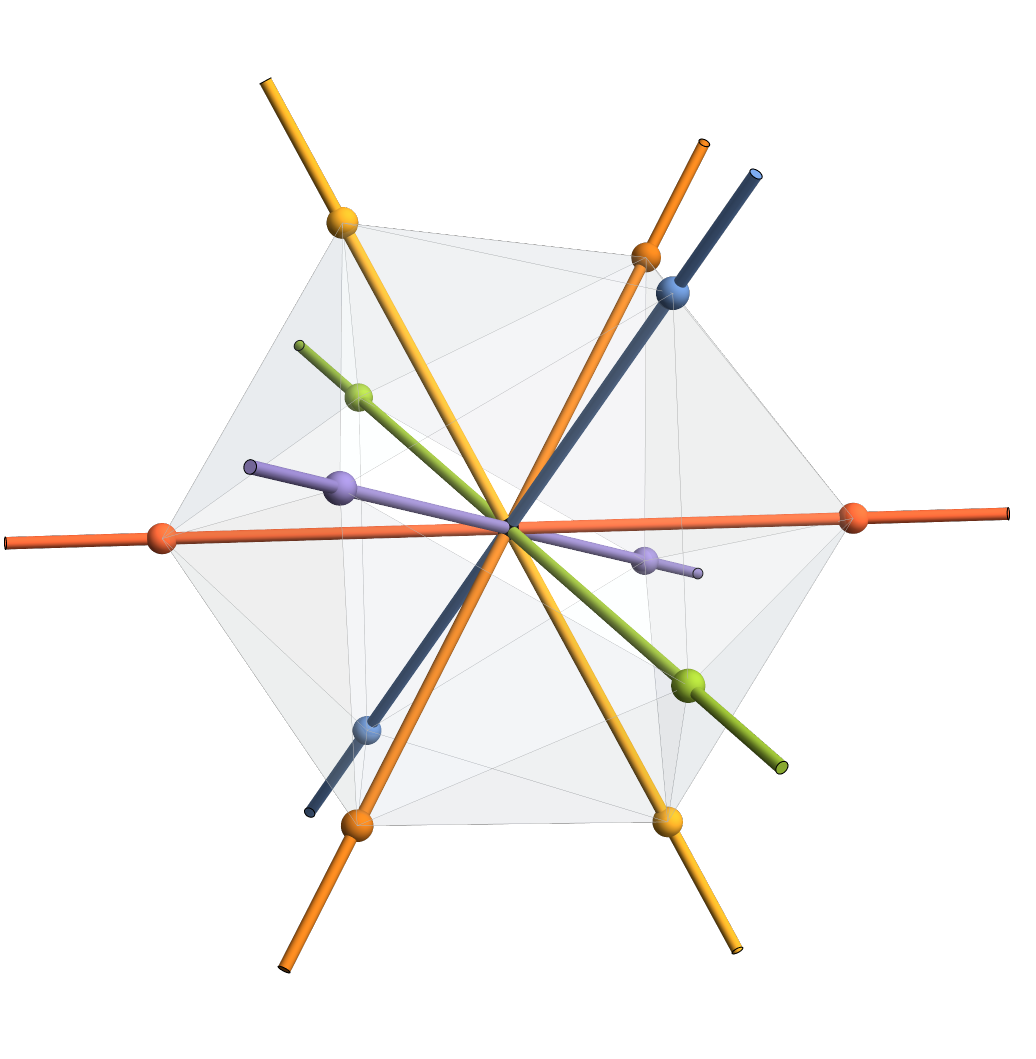}};
\end{tikzpicture}
\caption{Left: 3 lines corresponding to the 3-dimensional cross-polytope. Right: 6 lines corresponding to the icosahedron.}
    \end{figure}
\end{center}
\vspace{-10pt}

The standard cross-polytope $\left\{\pm e_1, \dots, \pm e_3 \right\}$ is a symmetric set of 6 points on the unit sphere $\mathbb{S}^2$ corresponding to 3 lines through the origin whose random rotations are used in \textsc{UnifOrtho}. Using $\phi = (1+\sqrt{5})/2$ to denote the golden ratio, the 6 lines pointing from the origin in the 6 directions
\begin{align*}
    (0,1,\phi), (0,1,-\phi), (1, \phi, 0), (1, -\phi, 0), (\phi, 0, 1) \quad \mbox{and} \quad (\phi, 0, -1)
\end{align*}
intersect $\mathbb{S}^2$ in 12 points that make up a regular icosahedron which is a spherical 5-design. This is never much worse but can be much better. 

\begin{theorem}[Icosahedron in $\mathbb{R}^3$] Let $f \in L^2(\mathbb{S}^2)$ be symmetric and suppose we have a computational budget of $L \in 6 \cdot \mathbb{N}$ lines. Then, using the same number $L$ of lines, the icosahedral estimator \textsc{Icosahedral} satisfies
$$ \mathbb{V}\left( \textsc{Icosahedral} \right) \leq 8 \cdot \mathbb{V}\left( \textsc{UnifOrtho} \right) $$
and no inverse inequality exists: for every $\varepsilon >0$, there exists a function such that $\mathbb{V}\left( \textsc{Icosahedral} \right) \leq \varepsilon \cdot \mathbb{V}\left( \textsc{UnifOrtho} \right)$.
\end{theorem}

\vspace{-10pt}
    \begin{figure}[h!]
        \centering
        \includegraphics[width = 0.8\textwidth]{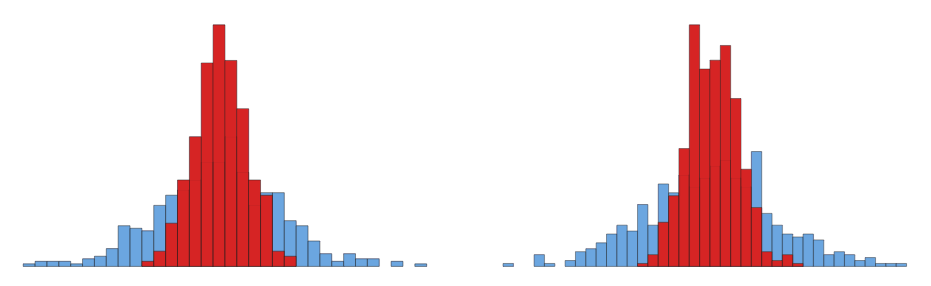}
        \caption{Two examples of two sets of $n=1000$ Gaussian random points in $\mathbb{R}^3$ and the sliced Wasserstein distance using $L=300$ lines: once using \textsc{UnifOrtho} (100 random rotations, blue) and once using icosahedral (50 random rotations, red). \textsc{Icosahedral} has a smaller variance.  More examples are in \S 4.}
        \label{fig:ex1}
    \end{figure}

Theorem 1 ensures that \textsc{Icosahedral} is not much worse than \textsc{UnifOrtho}. Numerical experiments (see Fig. \ref{fig:ex1}) show that it is \textit{typically} a bit better. 
One can construct examples where
$ \mathbb{V}\left( \textsc{Icosahedral} \right) > \mathbb{V}\left( \textsc{UnifOrtho} \right)$
but these examples are rare. We comment on this in greater detail after the proof of Theorem 1. 
In the asymptotic high-frequency regime, the estimator is completely comparable to \textsc{UnifOrtho} as well as, it should be mentioned, to classic \textsc{Monte Carlo} sampling: when the function $f$ is wildly unstructured, sampling in three orthogonal directions does not convey more information than sampling in three fully random directions. More formally, for every $\varepsilon >0$ there exists $N_0 \in \mathbb{N}$ such that for all functions that are orthogonal to the first $N_0$ spherical harmonics, one has 
$$ (1-\varepsilon) \cdot \mathbb{V}\left( \textsc{UnifOrtho} \right) \leq \mathbb{V}\left( \textsc{Icosahedral} \right) \leq (1+\varepsilon) \cdot \mathbb{V}\left( \textsc{UnifOrtho} \right).$$
This will also follow quickly from the proof of Theorem 1.

\subsection{An example in $\mathbb{R}^7$.} Spherical designs have been actively studied since the 1960s and much is known. A well-known construction \cite{bans} of a 5-design in $\mathbb{R}^7$ is derived from the $E_8$ construction in $\mathbb{R}^8$ and can be described as follows: take all 28 coordinate permutations of
$$ \frac{1}{2 \sqrt{6}} \left(3, 3, -1, -1, -1, -1, -1, -1\right) \qquad \mbox{in}~\mathbb{R}^8$$
together with all their 28 negatives. This leads to a set of 56 symmetric points in $\mathbb{R}^8$ whose coordinates all sum to 0 and all of which lie on the unit sphere. Now consider the 7-dimensional subspace 
$$ \left\{(x_1, x_2, \dots, x_8) \in \mathbb{R}^8: x_1 + x_2 + \dots + x_8 =0 \right\}$$
which is isomorphic to $\mathbb{R}^7$ and contains all 56 points on the unit sphere $\mathbb{S}^6 \subset \mathbb{R}^7$. This particular object was perhaps first described by Gosset (1900, \cite{gosset}) with earlier highly related work by Pl\"ucker and Cartan and a more concrete subsequent 1928 description by Coxeter \cite{coxeter}. We will refer to the set of 28 lines as \textsc{Gosset}.

\begin{theorem}[\textsc{Gosset} vs. \textsc{UnifOrtho}] Let $f \in L^2(\mathbb{S}^6)$ be symmetric and suppose that we have a computational budget of $L \in 28 \cdot \mathbb{N}$ lines.  Then, using the same number $L$ of lines, 
$$ \mathbb{V}\left( \textsc{Gosset} \right) \leq 1.3 \cdot \mathbb{V}\left( \textsc{UnifOrtho} \right) $$
and no inverse inequality exists: for every $\varepsilon >0$, there exists a function such that $\mathbb{V}\left( \textsc{Gosset} \right) \leq \varepsilon \cdot \mathbb{V}\left( \textsc{UnifOrtho} \right)$. 
Moreover, if the function 
$$ f(x) = \sum_{k=1}^{\infty} a_k \phi_k(x)$$
has decaying Fourier coefficients, i.e $|a_{2k +2}| < |a_{2k}|$, then
$$ \mathbb{V}\left( \textsc{Gosset} \right) <  \mathbb{V}\left( \textsc{UnifOrtho} \right).$$
\end{theorem}
This result mirrors the overall structure of Theorem 1 and this is not a coincidence: this is exactly the type of result which one can obtain for any given spherical design. There are examples where \textsc{Gosset} has a larger variance than \textsc{UnifOrtho} but these are rare. As before, in the high-frequency regime, both estimators are equally good: there is no real difference between any estimators of this type.

    \begin{figure}[h!]
        \centering
        \includegraphics[width = 0.9\textwidth]{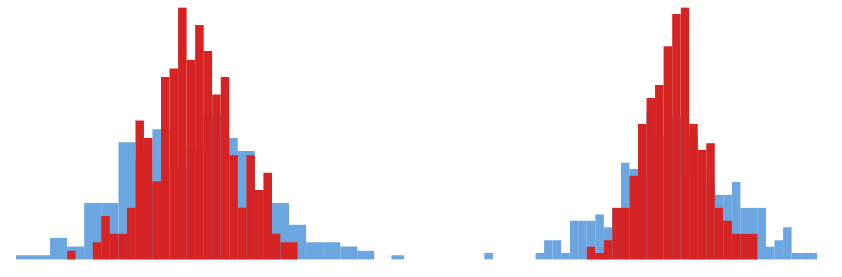}
        \caption{Two examples of $n=500$ points in $\mathbb{R}^7$ and the sliced Wasserstein distance using $448$ lines: once using \textsc{UnifOrtho} (64 random rotations, blue) and once using \textsc{Gosset} (16 random samples, red). \textsc{Gosset} has a smaller variance.}
        \label{fig:ex2}
    \end{figure}

\subsection{Heuristics.}
\begin{figure}[h!]
        \centering
        \includegraphics[width=\textwidth]{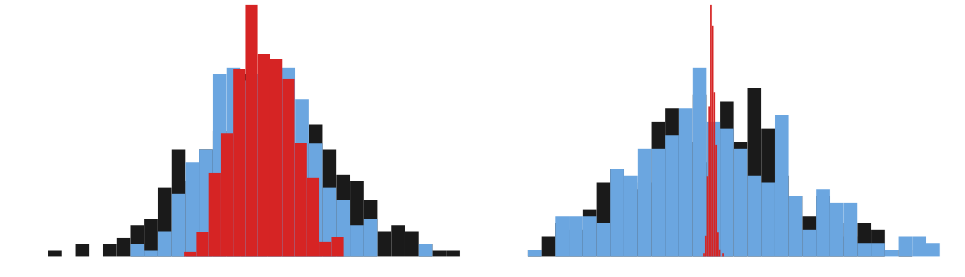}
        \caption{Case 1 and Case 2 illustrated. Black is \textsc{Monte-Carlo}, blue is \textsc{UnifOrtho} and red is \textsc{Gosset}.}
        \label{fig:ex3}
    \end{figure}

The purpose of this section is to describe a heuristic framework that explains what happens if we take a particular configuration of $s$ lines $\mathcal{L} = \left\{\ell_1, \dots, \ell_s \right\}$ and then apply $t$ random rotations using that set for a total of $s \cdot t$ line projections. The proof carried out in \S 3 implies that if the function $f:\mathbb{S}^{d-1} \rightarrow \mathbb{R}$ is expanded into spherical harmonics using
$$ f(x) = \sum_{k=1}^{\infty} a_{k} \phi_k(x),$$
then the estimator comprised of $s$ randomly rotated lines is an unbiased random variable with variance
$$ \mathbb{V}(\mbox{random rotation of}~\mathcal{L}) = \sum_{k=1}^{\infty} c(2k, \mathcal{L})^2 \cdot a_{2k}^2,$$
where $c(2k, \mathcal{L})$ may be thought of as a multiplier (which is completely explicit). Moreover, as $k$ becomes large, this multiplier ends up being close to a constant which captures the idea that clever line arrangements, independently of how clever they are, can never capture very high-frequency oscillations.
If we now take $t$ independent and identical copies of this random variable and average, we get
$$ \mathbb{V}(\mbox{average of}~t~\mbox{random rotations of}~\mathcal{L}) = \sum_{k=1}^{\infty} \frac{c(2k, \mathcal{L})^2}{t} \cdot a_{2k}^2.$$
Assuming the overall computational budget $s \cdot t$ to be fixed, this leads to an interesting dichotomy: do we want to spend it on few random rotations of clever arrangements of lines (which could serve to dampen the first few frequencies, $c(2k, \mathcal{L})$ could be 0 for small values of $k$) or do we spend the computational budget on getting a large value of $t$, a type of uniform dampening?  The answer is: it depends on the behavior of the $a_{2k}$. We illustrate this in two extreme settings (see Fig. \ref{fig:ex3}).\\

\textit{Case 1. High-frequency oscillations.} Consider two sets of $1000$ points in $\mathbb{R}^7$ sampled from two independent standard Gaussians and suppose we wish to compute $\mbox{SW}_2^2$. What one observes (see Fig. \ref{fig:ex3}) is that there is not a lot of difference between \textsc{Monte Carlo} and \textsc{UnifOrtho}. \textsc{Gosset} is a little bit better. This may be a somewhat accurate description of the `typical' scenario.\\
\textit{Case 2. Anisotropic perturbations.} A simple example where things are rather different is the following: consider the two sets of points to come from two independent Gaussian samples with different covariance matrices $\mbox{Id}_{7 \times 7} \pm \varepsilon A$ where $A$ has trace 0 and is diagonal with entries $(1,1,1,-1,-1,-1,0)$ and $\varepsilon \sim 0.5$. A Taylor expansion shows that this perturbs the relevant terms at the quartic level (polynomials of degree 4). This leads to a dramatic shift: \textsc{UnifOrtho} becomes slightly \textit{worse} than \textsc{Monte Carlo}. In contrast, \textsc{Gosset}, like any 5-design, completely annihilates polynomials of degree 4 and this leads to a very good estimator.\\

 There is no single best choice: the performance of each algorithm depends on the data. Case 2 also illustrates the lack of a definitive order: \textsc{UnifOrtho} (design of strength 3) can be worse than \textsc{Monte Carlo} (design of strength 1) yet \textsc{Gosset} (design of strength 5) dramatically outperforms both. This suggests that one natural idea would be to see how the data impacts the precise resolution of the function $f \in L^2(\mathbb{S}^{d-1})$ when decomposed into spherical harmonics; initial steps in this direction are due to Leluc, Dieuleveut, Portier, Segers, Zhuman \cite{leluc}. We also note that an analysis of \textsc{UnifOrtho}
 in terms of spherical harmonics was already carried out by  Petrovic-Bardenet-Desolneux \cite{pet}.

\subsection{Recommendations.}
The purpose of this short section is to summarize our recommendations for people actively using the sliced Wasserstein distance in practice. A more detailed analysis is in \S 4.

\begin{enumerate}
    \item $d=3$. Spherical designs on $\mathbb{S}^2$ have been actively studied by \textbf{Lebedev} \cite{lebedev} and give the highest accuracy. These sets are already available in the Python Optimal Transport (POT) Python package. Spirals such as the Fibonacci set are an acceptable alternative. 
    \item $4 \leq d \leq 50$. \textbf{5-designs} and \textbf{7-designs} as well as \textbf{projective Riesz} sets tend to give the best results. Suitable spherical designs can easily be found in the literature, though may be unavailable for small sampling budgets.
    \item $d \geq 50$. If a small \textbf{5-design} is known in the literature, it should be used, otherwise \textsc{UnifOrtho}, a simple, symmetric \textbf{3-design}, is a cheap and efficient alternative with a good theoretical guarantee.
    \item  If compute (or pre-computing and storing) is not a big issue, the \textbf{projective Riesz} sets tend to always be the best choice in any dimension $d \geq 4$. These sets can also easily be stored and reused.
\end{enumerate}

\section{Proofs of Theorem 1 and 2}

\subsection{The overall structure of the proofs.} The proofs for Theorem 1 and Theorem 2 follow the same overall structure which we now explain. We may assume without loss of generality that
$$ \int_{\mathbb{S}^{d-1}} f(x) dx = 0$$
since all these estimators are always unbiased: one can therefore subtract a constant without changing the result and one may as well subtract the true value to work with a function with mean value 0.
Since $f:\mathbb{S}^{d-1} \rightarrow \mathbb{R}$ is an $L^2$-function with mean value 0, we can expand $f$ in the basis given by the eigenfunctions of the Laplacian (spherical harmonics) and
write
$$ f(x) = \sum_{k=1}^{\infty} a_{k} \phi_k(x),$$
where $-\Delta \phi_k = \lambda_k \phi_k$ is an eigenfunction of the Laplacian and $0 < \lambda_1 < \lambda_2 < \dots$ are the distinct eigenvalues. It is worth pointing out that virtually everything is known about these objects (cf. the book of Dai \cite{dai}) but we will not require many details.
We assume without loss of generality that the eigenfunctions are normalized $\| \phi_k\|_{L^2(\mathbb{S}^{d-1})} = 1$. Let
$$ \mu = \frac{1}{n}\sum_{i=1}^{n} \delta_{x_i}$$
be a linear combination of Dirac measures on $n$ points. We are interested in the variance of the estimator given by applying a rotation $x \rightarrow Qx$ and then sampling in $\mu$. Since $f$ has mean value 0, we may use
$ \mathbb{V}(X) = \mathbb{E} X^2 - (\mathbb{E} X)^2 = \mathbb{E} X^2$
and therefore
\begin{align*}
    \int_{O(d)} \left( \int_{\mathbb{S}^{d-1}} f(Q x) d\mu \right)^2 dQ &=  \int_{O(d)} \left(\frac{1}{n} \sum_{i=1}^{n} \sum_{k=1}^{\infty} a_{k} \phi_k(Q x_i) \right)^2 dQ \\
    &= \frac{1}{n^2} \sum_{i,j=1}^{n} \sum_{k,\ell = 1}^{\infty} \int_{O(d)} a_k a_{\ell} \phi_k(Q x_i) \phi_{\ell}(Q x_j) d Q,
\end{align*} 
where $O(d)$ is the orthogonal group and $dQ$ denotes the Haar measure. Several simplifications take place: if $k \neq \ell$, then
$$ \int_{O(d)} \phi_k(Q x_i) \phi_{\ell}(Q x_j) d Q = 0$$
because $\phi_k$ and $\phi_{\ell}$ are orthogonal in $L^2(\mathbb{S}^{d-1})$. We may thus restrict ourselves to the diagonal case $k = \ell$ which simplifies the expression to \begin{align*}
   \int_{O(d)} \left( \int_{\mathbb{S}^{d-1}} f(Q x) d\mu \right)^2 dQ   &=  \frac{1}{n^2} \sum_{i,j=1}^{n} \sum_{k = 1}^{\infty} \int_{O(d)} a_k^2 \phi_k(Q x_i) \phi_{k}(Q x_j) d Q \\
    &= \sum_{k = 1}^{\infty}     \frac{a_k^2}{n^2} \sum_{i,j=1}^{n} \int_{O(d)} \phi_k(Q x_i) \phi_{k}(Q x_j) d Q.
\end{align*} 

The final ingredient is the Funk-Hecke formula telling us that the remaining integral only depends on the inner product between $x_i$ and $x_j$ and, more concretely, for $L^2-$normalized eigenfunctions,
$$ \int_{O(d)} \phi_k(Q x_i) \phi_{k}(Q x_j) d Q = g_k(\left\langle x_i, x_j \right\rangle),$$
where the function $ g_k(t) = P_k(t)$ reduces to the classical Legendre polynomials $P_k$  when $d=3$ while for $d \geq 4$ the function $g_k(t)$ is given in terms of ultra-spherical (or Gegenbauer) polynomials 
$$ g_k(t) = \frac{C_k^{\left( \frac{d-2}{2} \right)}(t)}{C_k^{\left( \frac{d-2}{2} \right)}(1)} = \frac{C_k^{\left( \frac{d-2}{2} \right)}(t)}{\binom{k+d -3}{k}}.$$
Altogether, we get the formula
\begin{align*}
  \mbox{Variance of estimator}\left[\mu\left(f\right)\right] =    \sum_{k=1}^{\infty} \frac{a_k^2}{n^2} \left(\sum_{i,j=1}^{n} g_k(\left\langle x_i, x_j \right\rangle) \right).
\end{align*}
If we now want to show that the variance of a certain estimator is strictly smaller than the variance of another estimator for \textit{any} function $f \in L^2(\mathbb{S}^{d-1})$, then this requires the same inequality for the weight factors $\sum_{i,j=1}^{n} g_k(\left\langle x_i, x_j \right\rangle)$. For any fixed set of sampling points, this becomes an inequality involving only inner products and Legendre/Gegenbauer polynomials.

\subsection{Proof of Theorem 1}
\begin{proof} We start by analyzing the behavior of \textsc{UnifOrtho}. Since $f$ is symmetric, sampling in $e_1, e_2, e_3$ and averaging is the same as sampling in $\pm e_1, \pm e_2, \pm e_3$ and then averaging. This gives us a total of 6 sampling points and thus, applying the identity from the previous section,
$$ \mbox{Variance of estimator}\left[\mu\left(f\right)\right] = \sum_{k=1}^{\infty} \frac{a_k^2}{36} \sum_{i,j=1}^{6} P_k(\left\langle x_i, x_j \right\rangle).$$
We have $P_k(-1) = (-1)^k, P_k(1) = 1$ and $P_k(0) = 0$ whenever $k$ is odd. For the set of 6 (symmetric) points (corresponding to 3 lines) under consideration, we 
have 6 times the inner product 1, 6 times the inner product $-1$ and $24$ times the inner product 0. Therefore 
\begin{align*}
     \sum_{k=1}^{\infty} \frac{a_k^2}{36} \sum_{i,j=1}^{6} P_k(\left\langle x_i, x_j \right\rangle) &= \sum_{k = 1}^{\infty} \frac{ a_k^2}{36}\left[ 6 + 6 (-1)^{k} + 24 P_k(0) \right] \\
&= \sum_{k = 1}^{\infty} \frac{ a_{2k}^2}{36}\left[ 6 + 6 (-1)^{2k} + 24 P_{2k}(0) \right] \\
&= \sum_{k = 1}^{\infty} a_{2k}^2\left[ \frac{1}{3} + \frac{2}{3} P_{2k}(0) \right].
\end{align*}
Now we compare this to the 12 symmetric points of the icosahedron (corresponding to the 6 lines). Here, we have 12 pairs whose inner product evaluates to 1 and 12 pairs whose inner product evaluates to -1. A computation, relying on the explicit structure of the coordinates of the design, shows that, moreover, each point has 5 other points with inner product $1/\sqrt{5}$ and 5 other points with inner product $-1/\sqrt{5}$. Thus, using again the formula from the previous section and simplifying in the same manner, we get
$$ \mbox{\textsc{Icosahedral} variance}=  \sum_{k = 1}^{\infty} a_{2k}^2\left[ \frac{1}{6} + \frac{5}{6} \cdot P_{2k}\left( \frac{1}{\sqrt{5}} \right)\right]  .$$
These computations are with regard to a simple random rotation.  If we are given a total computational budget of $L$ lines ($L$ being a multiple of 6), then \textsc{UnifOrtho} averages over $L/3$ independent instances of the first type.
Given a random variable $X$ and averaging over $L/3$ independent copies gives, using linearity of variance of independent random variables,
$$ \mathbb{V} \left( \frac{X_1 + \dots + X_{L/3}}{L/3} \right) = \frac{1}{(L/3)^2} \mathbb{V} (X_1 + \dots + X_{L/3}) = \frac{3}{L} \mathbb{V}X.$$
We thus end up with
$$ \mbox{\textsc{UnifOrtho} variance} = \frac{3}{L} \sum_{k = 1}^{\infty} a_{2k}^2\left[ \frac{1}{3} + \frac{2}{3} P_{2k}(0) \right].$$
The term $k=1$ in this sum corresponds to quadratic polynomials: the cross-polytope is a $3-$design which annihilates such polynomials which should be reflected in the sum and indeed $1/3 + (2/3) P_{2}(0) = 0$. Therefore, we can also write
$$ \mbox{\textsc{UnifOrtho} variance} = \frac{1}{L} \sum_{k = 2}^{\infty} a_{2k}^2\left[ 1 + 2 \cdot P_{2k}(0) \right].$$
In contrast, using the new estimator, we are only allowed $L/6$ independent random realizations. Moreover, since it corresponds to a spherical $5-$design, the first two terms are annihilated ($P_{2}(1/\sqrt{5}) = -1/5 = P_{4}(1/\sqrt{5})$) and thus
$$ \mbox{\textsc{Icosahedral} variance} = \frac{1}{L} \sum_{k = 3}^{\infty} a_{2k}^2\left[ 1 + 5 \cdot P_{2k}\left( \frac{1}{\sqrt{5}} \right)\right].$$
As $k \rightarrow \infty$, we have
$$ \left| P_{2k}(0)\right| + \left| P_{2k}\left( \frac{1}{\sqrt{5}} \right)\right| \leq \frac{C}{\sqrt{k}}$$
which shows that, asymptotically, the two expressions have the same leading order term. A simple computation for small values of $k$ coupled with the asymptotic bound shows that
$$  1 + 5 \cdot P_{2k}\left( \frac{1}{\sqrt{5}} \right) \leq 8 \cdot \left(  1 + 2 \cdot P_{2k}(0)\right)$$
which establishes the other part of the result. Since the left-hand side vanishes for $k=2$ while the right-hand side does not, this also shows that there cannot be an inverse inequality and we get the full result.
\end{proof}

The proof shows quite a bit more since it gives complete control on each eigenspace. While both coefficients are approximately (and asymptotically 1), the icosahedral estimator is better behaved on very low frequencies and this is what leads to an improvement in practice.

\subsection{Proof of Theorem 2}
\begin{proof} The proof of Theorem 2 follows the same overall architecture as the proof of Theorem 1. We start by computing the variance for a single application of \textsc{UnifOrtho}. Having 7 unit vectors leads to a total of 14 sampling points: 14 pairs have inner product 1 and 14 others inner product -1, the remaining inner products are all 0 and we get a very similar expression to what we had before: recalling that
$$ g_k(t) = \frac{C_k^{\left( \frac{d-2}{2} \right)}(t)}{C_k^{\left( \frac{d-2}{2} \right)}(1)} = \frac{C_k^{\left( \frac{d-2}{2} \right)}(t)}{\binom{k+d -3}{k}} = \frac{C_k^{5/2}(t)}{\binom{k+4}{k}}.$$
denotes the Gegenbauer polynomial, here $C^{(5/2)}_k(t)$, one has
\begin{align*}
     \sum_{k=1}^{\infty} \frac{a_k^2}{196} \sum_{i,j=1}^{14} g_k(\left\langle x_i, x_j \right\rangle) &= \sum_{k = 1}^{\infty} \frac{ a_k^2}{196}\left[ 14 + 14 (-1)^{k} + 168 g_k(0) \right] \\
&= \sum_{k = 1}^{\infty} \frac{ a_{2k}^2}{196}\left[ 14 + 14 (-1)^{2k} + 168 g_{2k}(0) \right] \\
&= \sum_{k = 1}^{\infty} a_{2k}^2\left[ \frac{1}{7} + \frac{6}{7} \cdot g_{2k}(0) \right].
\end{align*}
As for the spherical design, an explicit look at its structure shows that for each individual $x_i$, there exists a single $x_j$ such that $\left\langle x_i, x_j \right\rangle = 1$ (that is $j=i$), there are 27 other points with inner product 1/3, another 27 points with inner product $-1/3$ and a single point with inner product $-1$. This leads us to variance
\begin{align*}
     \sum_{k=1}^{\infty} \frac{a_k^2}{56^2} \sum_{i,j=1}^{56} g_k(\left\langle x_i, x_j \right\rangle) &= \sum_{k = 1}^{\infty} \frac{ a_k^2}{56^2}\left[ 56 + 56 (-1)^{k} + 56\cdot 27 g_k(1/3) + 56\cdot 27 g_k(-1/3)  \right] \\
&= \sum_{k = 1}^{\infty} \frac{ a_{2k}^2}{56^2}\left[ 112 + 56 \cdot 54 \cdot g_{2k}(1/3) \right] \\
&= \sum_{k = 1}^{\infty} a_{2k}^2\left[ \frac{1}{28} + \frac{27}{28} \cdot g_{2k}(1/3) \right].
\end{align*}
Having a total computational budget of $L$ lines, $L$ being a multiple of 28, we note that a single application of the 5-design estimators requires the evaluation of 28 lines whereas a single application of \textsc{UnifOrtho} only requires the evaluation of 7 lines. Thus, as above, we end up with
$$  \frac{1}{L}\sum_{k = 1}^{\infty} a_{2k}^2\left[ 1 + 6\cdot g_{2k}(0) \right] \qquad \mbox{and} \qquad \frac{1}{L}\sum_{k = 1}^{\infty} a_{2k}^2\left[ 1 + 27\cdot g_{2k}(1/3) \right].$$
We have, for all $k \geq 1$, the inequality
$$ 1 + 27\cdot g_{2k}(1/3)  \leq 1.3 \cdot \left[ 1 + 6\cdot g_{2k}(0) \right]$$
which implies the variance estimate.  Since one of them is a 5-design while the other is only a 3-design, no reverse inequality is possible. It remains to prove the monotonicity result: if $|a_{2k+2}| \leq |a_{2k}|$, then \textsc{Gosset} has a smaller variance than \textsc{UnifOrtho}.
This amounts to proving that
$$ D= \sum_{k = 1}^{\infty}  a_{2k}^2 \left(  6\cdot g_{2k}(0) - 27 \cdot g_{2k}(1/3)\right) \geq 0.$$
Summation by parts allows us to rewrite this difference as
\begin{align*}
    D  = \sum_{M=1}^{\infty} (a_{2M}^2 - a_{2M + 2}^2) \cdot \sum_{k=1}^{M} \left(  6\cdot g_{2k}(0) - 27 \cdot g_{2k}(1/3)\right).
\end{align*}
The desired positivity then follows immediately from showing that, for all $M \in \mathbb{N}$,
$$ \sum_{k = 1}^{M}   6\cdot g_{2k}(0) \geq  \sum_{k = 1}^{M}   27\cdot g_{2k}(1/3).$$
This is true, numerically, for $1 \leq M \leq 100$. For $M=100$, the difference between the left-hand side and the right-hand side is on the order of $\sim 0.7$. Standard decay estimates for Gegenbauer polynomials (Abramowitz-Stegun \cite[\S 22.14]{ab})  imply that this gap is too large to be closed by the remaining terms.
\end{proof}

\section{Numerical Experiments}

\subsection{Sampling techniques and existing techniques} \cite{nguyen,pet, sisouk} describe a number of techniques and test sets in detail. Given the clear explanations and results in these three detailed papers, we provide only enough descriptions to remain self-contained and refer the reader to \cite{nguyen,pet, sisouk} for more details.
\smallskip

\textit{Orthonormal sampling.} \textsc{UnifOrtho}, introduced in~\cite{rowland} (but see also \cite{yu}), samples $\lfloor L/d\rfloor+1$ orthonormal bases. The first $\lfloor L/d\rfloor$ directly give the corresponding number of points, while the last basis is truncated to obtain $n$ total lines. From our analysis of the designs, we remove this last truncated component, even if it means sampling fewer points than the available budget. This guarantees that our sampling set forms a 3-design. 
\smallskip

\textit{Gaussian-mapping.} Starting from a low-discrepancy sequence in $[0,1]^d$, one can use the inverse cumulative distribution function $\Phi^{-1}$ of $\mathcal{N}(0,1)$ to map the sequence to the sphere, as mentioned in~\cite{basu}. For a point $x$, the mapped point on the sphere is given by $\Phi^{-1}(x)/\|\Phi^{-1}(x)\|$ (entry-wise). Low-discrepancy sequences are known to have quickly degrading performance in higher dimensions~\cite{niederreiter92}.
\smallskip

\textit{Spiral mapping.} Introduced by~\cite{rakhmanov}, and with guaranteed theoretical properties obtained in~\cite{brauchart,hardin}, this approach defines a ``spiral'' of points perfectly distributed on the $z$-axis. It is limited to dimension 3. The polar coordinates of the $i$-th point are defined by
\begin{align*}
    x_i&=\sin\left(\arccos(z_i)\right)\cos\left(1.8\sqrt{L}\arccos(z_i)\right)\\
    y_i&=\sin\left(\arccos(z_i)\right)\sin\left(1.8\sqrt{L}\arccos(z_i)\right)\\
    z_i&=1-\frac{2i-1}{L}
\end{align*}
 A slight modification of the $1.8\sqrt{L}$ term leads to the Fibonacci spiral set in~\cite{sisouk}.
\smallskip

\textit{Spherical Sliced-Wasserstein.} Introduced in~\cite{bonet_sliced}, this approach samples on the sphere by minimizing a sliced Wasserstein distance on the sphere: rather than projecting onto lines, the projection is done on circles. Given a discrete set of samples, one can compute its distance to the uniform distribution relative to this spherical sliced-Wasserstein measure. This distance can then be minimized via projected gradient descent to obtain the desired point set on the sphere.
\smallskip

\textit{Riesz minimizers.} These point sets $P=(x_i)_{1\leq i\leq n}$ are generated by minimizing the energy, for some $s>0$,
$$\sum_{i,j=1 \atop i \neq j}^{n}\frac{1}{\|x_i-x_j\|^s} \qquad \mbox{or} \qquad \sum_{i,j=1 \atop i \neq j}^n \log \left(\frac{1}{\|x_i-x_j\|^s}\right)$$ when $s=0$. The value of $s$ does not seem to matter terribly. \cite{sisouk} takes $s=0.1$ for its experiments, we use $s=1$ or $s=2$. Obtaining provably optimal global minimizers is an open problem, but good local minimizers can be obtained via a simple gradient descent or the B-LFGS algorithm. While not difficult to do, we note that the cost of sampling these sets is non-negligible.

\subsection{Sampling techniques, new suggestions.} We now turn to the new approaches linked to both projective approaches and spherical designs. We give simple pointers for generating these sets. Practitioners may want to explore the spherical design literature to find the set that corresponds best to their specific problem. 
\smallskip

\textit{Projective Riesz.} As mentioned in \S2.1, the Riesz energy should be replaced by the projective Riesz energy. There is no added computational cost, the sets can be generated in exactly the same way as for the traditional Riesz approach.
\smallskip

\textit{Some well-known spherical designs.} As seen in \S2.4, there are a number of classical spherical designs. These include for example the octahedron, the dodecahedron and the icosahedron on $\mathbb{S}^2$, or the lattices $E_7$ and $E_8$. \cite[p.1398-1399]{bannai} contains some of these examples which have fewer lines than the spherical designs that are easily found computationally. They are referred to by names in the plots.

\smallskip

\textit{Generating new designs.} It is also possible to numerically search for spherical designs. On $\mathbb{S}^2$, one such approach is described in~\cite{ahrens}, which we refer to as Ahrens-Beylkin. It involves generating a set of points invariant by rotation by the icosahedron (this can be changed to the octahedron), the obtained set is a (usually higher order) spherical design. In higher dimensions, a somewhat similar approach involves minimizing a design energy involving Gegenbauer polynomials, as done in~\cite{sloan} using an idea from~\cite{delsarte}. This technique is the most expensive of them all, however, the designs are only dependent on $d$ and $L$ being large enough for the design to even exist. Once a design has been found, it can be re-used for any setting with a greater $L$ by adding multiple copies of it, as in the orthonormal sampling case.
\smallskip

\textit{Lebedev quadratures.} These constructions are limited to $\mathbb{S}^2$, and consist of a family of weighted designs with varying precision parameters introduced by Lebedev~\cite{lebedev}. They are already available in the Python package Python Optimal Transport (POT), and do not require any additional computations. We recommend choosing as high a precision parameter as possible given the number of lines $L$.

\subsection{Multivariate Gaussians}

Multivariate Gaussians are the default test case in past papers~\cite{nguyen,sisouk} and a natural source of examples. In each case, Gaussians are sampled in the same way as in~\cite{leluc,nguyen,sisouk}. We take two means $x,y\sim\mathcal{N}(\mathds{1}_d,I_d)$, where $\mathds{1}_d$ is the all-ones vector, and covariance matrices $X=\Sigma_x\Sigma_x^T$, $Y=\Sigma_y\Sigma_y^T$ where each matrix entry is drawn from $\mathcal{N}(0,1)$. From these, we generate $L$ samples $x_1,\ldots,x_L\sim\mathcal{N}(x,X)$ and $L$ samples $y_1,\ldots,y_L\sim\mathcal{N}(y,Y)$. In all cases, we do 100 runs for each method, with a random rotation applied to the sampling set in between each run. We do not need to sample from the Gaussians as there is a closed form expression for the Wasserstein distance after projection.

\begin{figure}[h!]
    \centering
    \includegraphics[width=\linewidth]{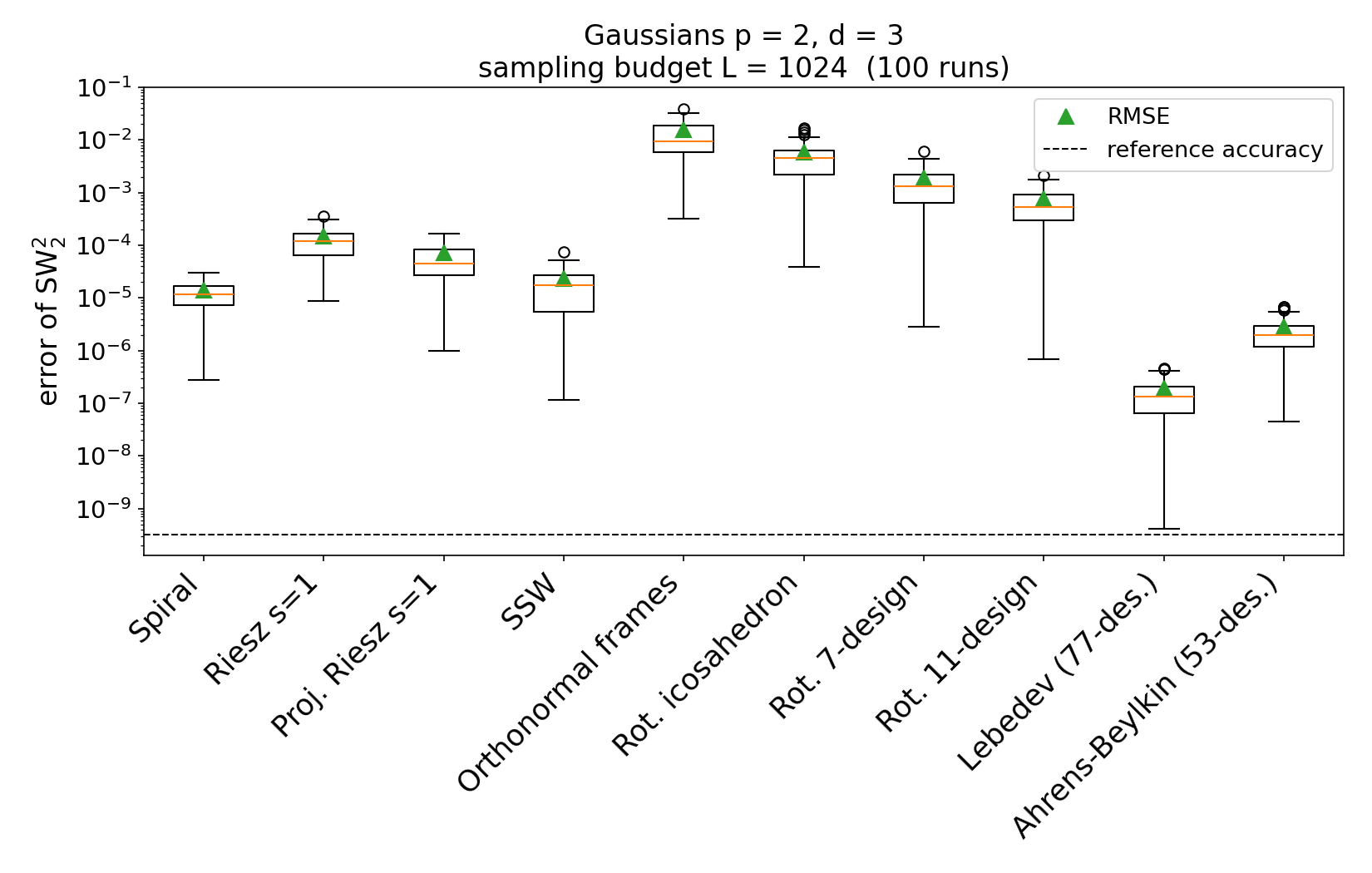}
    \caption{Boxplot of the different methods for $L=1024$, $d=3$ and $p=2$, root mean squared error for readability. The icosahedron is a 5-design, while the 7 and 11-designs were numerically generated. Note that the Lebedev and Ahrens-Beylkin sets are \textit{weighted} designs.}
    \label{fig:3d_1}
\end{figure}

The first setting is dimension 3, Figure~\ref{fig:3d_1} provides the boxplots of the different methods tried for $L=1024$, to show more precisely the variance of each method. Unsurprisingly, orthonormal frames are the worst method, and as the regularity of the spherical design increases from 3-design (orthonormal) to 11-designs, the (root) mean-squared error (MSE) improves. Projective Riesz very slightly outperforms Riesz, which is an observation that holds for all the settings considered. As in~\cite{nguyen,sisouk}, the Riesz sets, spherical sliced-Wasserstein sets and the spiral set perform very strongly. However, they are comprehensively beaten by both the Ahrens-Beylkin construction and the Lebedev sets (both of which are spherical designs).

\begin{figure}[h!]
    \centering
    \includegraphics[width=\linewidth]{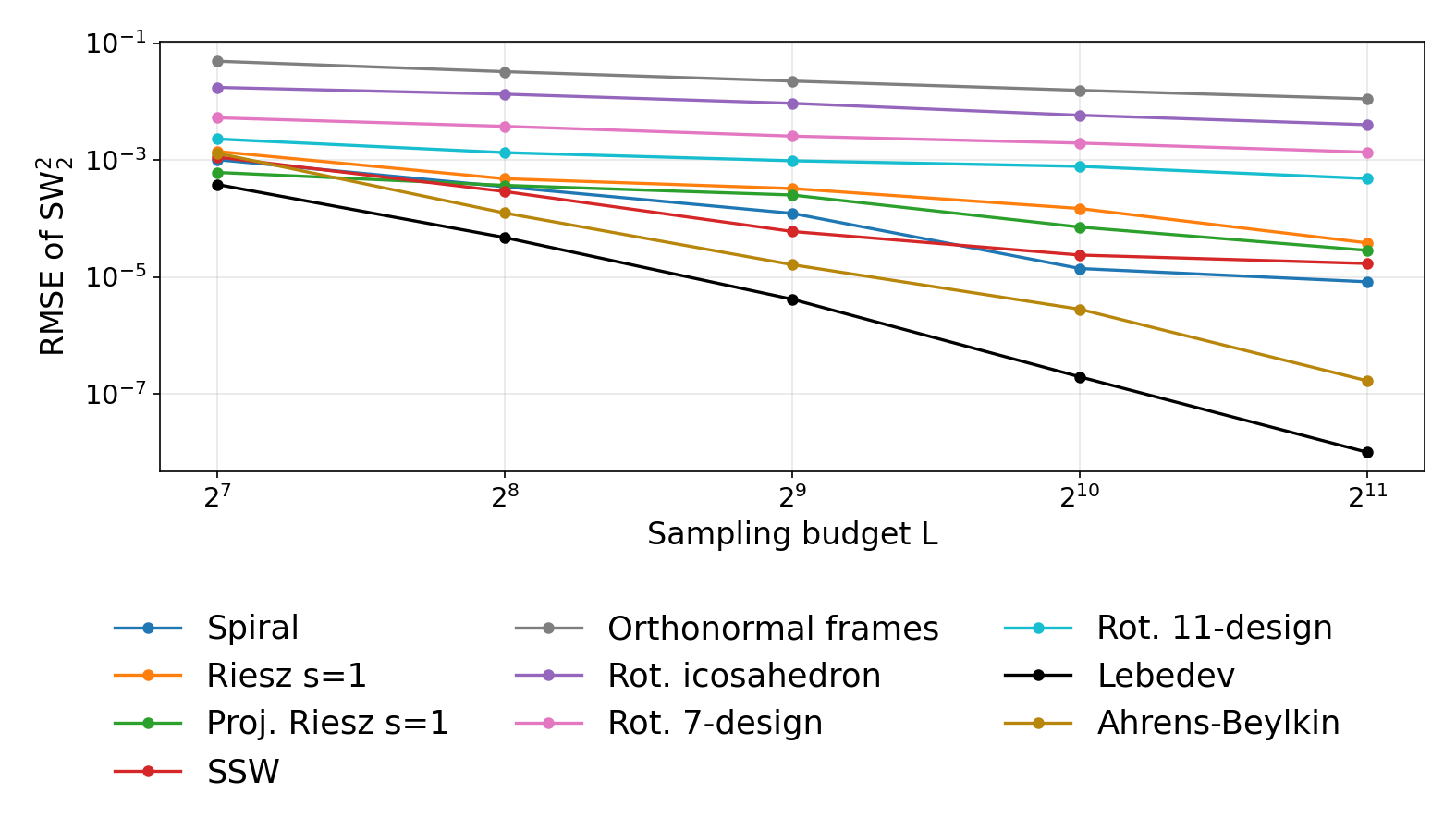}
    \caption{Root MSE for the different methods as the number of lines sampled increases from $L=128$ to $L=2048$ in $d=3$, $p=2$. The icosahedron is a 5-design. The design strength of Lebedev and Ahrens-Beylkin increase with $L$.}
    \label{fig:3d_2}
\end{figure}

We also report the evolution of the mean-squared error as the number of lines increases in Figure~\ref{fig:3d_2}. Our experiments use $p=2$ as the Wasserstein parameter, just like~\cite{leluc,sisouk}. We did not observe meaningful differences in ranking the different techniques based for $p=1$ and $p=3$. The main change was how stark the gaps were between techniques: a higher $p$ leads to larger differences.

\begin{table}[h!]
\centering
\small
\setlength{\tabcolsep}{4pt}
\caption{MSE of $\mathrm{SW}_2^2$ estimates between Gaussians, $d \in \{4, 5\}$, over 100 random rotations, for sampling budgets $L = 256$ and $L = 1024$. Best value per column in bold. $^\dagger$Root systems: $D_4$ (5-design), $E_7$ (5-design).}
\label{tab:45d}
\begin{tabular}{lcccc}
\toprule
 & \multicolumn{2}{c}{$d = 4$} & \multicolumn{2}{c}{$d = 5$} \\
\cmidrule(lr){2-3} \cmidrule(lr){4-5}
Method & $L=256$ & $L=1024$ & $L=256$ & $L=1024$ \\
\midrule
Orthonormal frames & $2.3\cdot 10^{-3}$ & $9.0\cdot 10^{-4}$ & $4.7\cdot 10^{-3}$ & $1.3\cdot 10^{-3}$ \\
Riesz & $3.8\cdot 10^{-6}$ & $8.2\cdot 10^{-8}$ & $6.9\cdot 10^{-5}$ & $2.3\cdot 10^{-6}$ \\
Projective Riesz & $\mathbf{1.1\cdot 10^{-6}}$ & $\mathbf{3.7\cdot 10^{-8}}$ & $\mathbf{2.8\cdot 10^{-5}}$ & $\mathbf{7.8\cdot 10^{-7}}$ \\
Classical design$^\dagger$ & $2.6\cdot 10^{-4}$ & $7.5\cdot 10^{-5}$ & $1.9\cdot 10^{-4}$ & $4.5\cdot 10^{-5}$ \\
Numerical 5-design & $3.0\cdot 10^{-4}$ & $4.8\cdot 10^{-5}$ & $4.0\cdot 10^{-4}$ & $7.1\cdot 10^{-5}$ \\
Numerical 7-design & $7.1\cdot 10^{-5}$ & $1.6\cdot 10^{-5}$ & $7.2\cdot 10^{-5}$ & $1.2\cdot 10^{-5}$ \\
SSW & $7.8\cdot 10^{-6}$ & $1.1\cdot 10^{-7}$ & $1.5\cdot 10^{-4}$ & $6.8\cdot 10^{-6}$ \\
\bottomrule
\end{tabular}
\end{table}

Table~\ref{tab:45d} gives a quicker overview of the behaviors in dimensions 4 and 7. ``Classical'' designs refers to well-known designs in these dimensions: $D_4$, $E_7$, while the other designs refer to numerically generated designs (usually with more points in the basic block). Trends confirm the observations of $d=3$, though we no longer have the Ahrens-Beylkin and Lebedev constructions. Increasing the parameter of the spherical design improves the values as long as $L$ is much greater than the base size of the designs, and (projective) Riesz is the best performing method. A somewhat curious observation is that it is possible, sometimes, for numerically-generated spherical designs to outperform the smaller, classical constructions. This comes from the error made on polynomials of a specific order, as explained in \S4.5. 

\begin{table}[h!]
\centering
\small
\setlength{\tabcolsep}{4pt}
\caption{MSE of $\mathrm{SW}_2^2$ estimates on Gaussians. The best value is in bold, true value obtained via closed-form expression. The numerical 5-design needs more than $L$ directions (478 per antipodal copy in $d = 20$, 6003 in $d = 50$).}
\label{tab:20_50d}
\begin{tabular}{lcccc}
\toprule
 & \multicolumn{2}{c}{$d = 20$} & \multicolumn{2}{c}{$d = 50$} \\
\cmidrule(lr){2-3} \cmidrule(lr){4-5}
Method & $L=256$ & $L=1024$ & $L=256$ & $L=1024$ \\
\midrule
Riesz & $1.0\cdot 10^{-3}$ & $6.4\cdot 10^{-5}$ & $8.1\cdot 10^{-3}$ & $1.0\cdot 10^{-3}$ \\
Projective Riesz & $\mathbf{7.9\cdot 10^{-4}}$ & $\mathbf{3.8\cdot 10^{-5}}$ & $\mathbf{5.5\cdot 10^{-3}}$ & $\mathbf{8.2\cdot 10^{-4}}$ \\
Orthonormal frames & $5.9\cdot 10^{-3}$ & $1.5\cdot 10^{-3}$ & $6.0\cdot 10^{-3}$ & $1.5\cdot 10^{-3}$ \\
Numerical 5-design & -- & $5.1\cdot 10^{-5}$ & -- & -- \\
\bottomrule
\end{tabular}
\end{table}

Finally, we turn to higher dimensions with $d=20$ and $d=50$ in Table~\ref{tab:20_50d}. As the dimension keeps increasing, the methods get more and more comparable. It also becomes harder to generate spherical designs for high parameters: a well-known result of Delsarte-Goethals-Seidel \cite{delsarte} implies that a $5-$design in $d$ dimension needs $\Omega(d^2)$ lines: they necessarily become larger as the dimension increases. In these settings, orthonormal frames become a convenient candidate: they are much faster to compute than the other sets, while still bringing theoretical guarantees as they are 3-designs.

\subsection{ShapeNet images}

Moving to a more realistic setting than the Gaussians, we consider images from the Shapenet dataset~\cite{shapenet}.

\begin{figure}[h!]
    \centering
    \includegraphics[width=\linewidth]{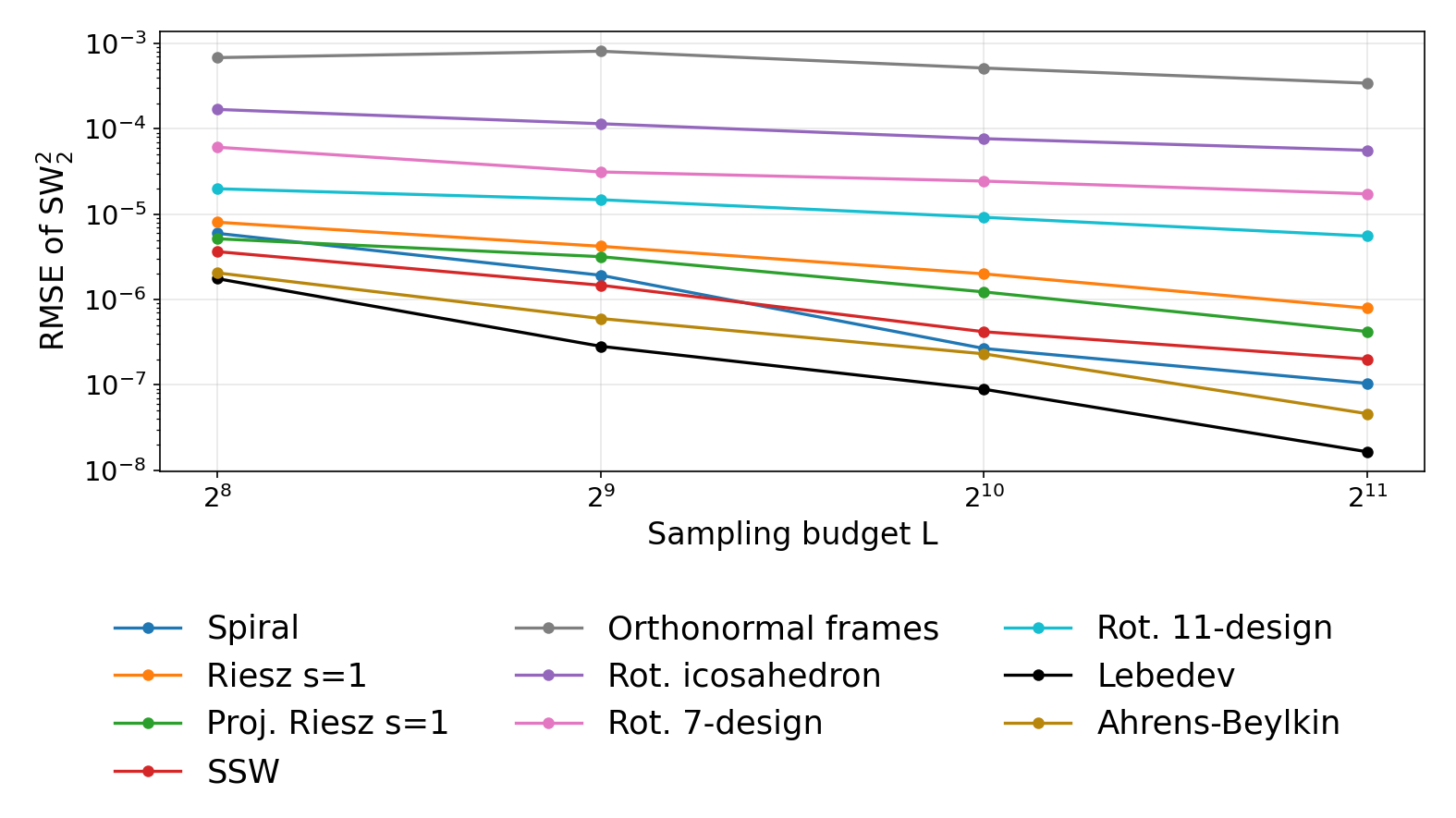}
    \vspace{-25pt}
    \caption{Images 8 and 32 from ShapeNet, evolution of the root MSE with $n$. Lebedev is the best method for all values of $n$, followed by Ahrens-Beylkin, spherical sliced-Wasserstein and projective Riesz.}
    \label{fig:8-32}
\end{figure}
 These were the images used in the Spherical harmonics Control Variates experiments in~\cite{leluc} and that are in the code they made available on github. The same methods as for the $d=3$ setting for Gaussians are considered, and we again report results for $p=2$. 
The true value is estimated using 4 million points from the spiral set. When repeating this estimation using different budgets (still in the millions of points), the error is \emph{far} smaller than the smallest error in the experiments, if there is a bias it is negligible. Results are by and large very similar except that the spherical sliced-Wasserstein approach is now doing better than Riesz. Identical results were obtained for the pairs $(32,35)$ and $(8,35)$.

\subsection{Errors based on polynomial degrees}
In some of our experiments a classical spherical design with few lines was outperformed by a non-classical design of the same strength with more lines \textit{despite} allocating the same global line budget to both. Some classical spherical designs, like the $D_4$ root system, happen to have very specific errors when approximating polynomials of certain degrees.

\begin{table}[h!]
\centering
\small
\caption{Integration error of spherical harmonics on $\mathbb{S}^3$ ($d = 4$) by degree $\ell$: RMS error, over uniformly random rotations of the point set, of a degree-$\ell$ harmonic with unit $L^2$ norm, $e_\ell = \big(N^{-2}\sum_{i,j} G_\ell(\langle x_i, x_j\rangle)\big)^{1/2}$ with $G_\ell$ the normalized Gegenbauer polynomial. Entries $0$ are exact to machine precision.}
\label{tab:degrees}
\begin{tabular}{ccc}
\toprule
Degree $\ell$ & $D_4$ roots ($N = 24$) & Numerical 5-design ($N = 32$) \\
\midrule
5 & $0$ & $0$ \\
6 & $0.378$ & $0.287$ \\
7 & $0$ & $0$ \\
8 & $0.333$ & $0.282$ \\
9 & $0$ & $0$ \\
10 & $0$ & $0.216$ \\
11 & $0$ & $0$ \\
12 & $0.392$ & $0.262$ \\
\bottomrule
\end{tabular}
\end{table}

 By definition of 5-designs, they do not make any mistake when approximating polynomials of degree 5 or less. However, the $D_4$ design makes a significant error when approximating polynomials of degree 6 and 8 as described in Table~\ref{tab:degrees}. On the other hand, the numerically generated design makes a smaller error for these degrees. For experiments where the degree 6 terms dominates the next ones, this makes the smaller $D_4$ design worse than the numerically-generated one.
 A similar observation can be made between the icosahedron and the dodecahedron in dimension 3: both are 5-designs, but the icosahedron makes a much larger mistake for degree 6 while the dodecahedron makes a larger mistake for degree 10.

\section*{Acknowledgments}
This work was inspired by a talk given by Vladimir Petrovic at the CIRM conference ``Point configurations: from statistical physics to potential theory'' in May 2026. Claude Opus 5.5 was used to generate code to produce numerical examples, Gemini in conjunction with Mathematica was used to generate some of the figures, AI was not used in any other way.

\end{document}